\documentclass[11pt]{amsart}

\usepackage[utf8]{inputenc}
\usepackage[T1]{fontenc}
\usepackage{amsmath,amssymb,amsthm,mathtools}
\usepackage{bm}
\usepackage{graphicx}
\usepackage{booktabs}
\usepackage{enumitem}
\usepackage[colorlinks=true,linkcolor=blue,citecolor=blue,urlcolor=blue]{hyperref}

\theoremstyle{plain}
\newtheorem{theorem}{Theorem}[section]
\newtheorem{lemma}[theorem]{Lemma}
\newtheorem{proposition}[theorem]{Proposition}

\newtheorem{conjecture}[theorem]{Conjecture}

\theoremstyle{definition}

\theoremstyle{remark}
\newtheorem{remark}{Remark}[section]

\title[Sharp Exponents under the Truncated Rotar Functional]{Sharp Non-Asymptotic Interpolation Exponents under the Truncated Rotar Functional}
\author{Tran Manh Tuong}
\address{Faculty of Data Science, University of Finance - Marketing, Ho Chi Minh City, Vietnam}
\email{tmtuong@ufm.edu.vn}
\date{December 18, 2026}

\begin{document}

\maketitle

\begin{abstract}
We establish exact non-asymptotic comparison exponents $(\alpha^*, \beta^*) = (1/4, 1/2)$ between the Kolmogorov distance $\Delta(X, Z)$, the Wasserstein-1 distance $W_1(X, Z)$, and the truncated Rotar-type functional $\kappa_1(X)$ over all standardized random variables $X$ with finite second moments, and extend the Kolmogorov analysis to arbitrary independent sums $S_m/B_m$ ($m \ge 1$) under the collective-scale functional $\tilde{\kappa}_m$. For $m = 1$, upper bounds $\Delta(X, Z) \le (36\varphi(0)^3)^{1/4}\kappa_1(X)^{1/4}$ and $W_1(X, Z) \le \sqrt{8}\,\kappa_1(X)^{1/2}$ are proved via monotonicity, a boundary-crossing lemma, and smooth truncation, with matching minimax lower bounds attained by a local variance-matched Gaussian surgery $Y_r$. For $m \ge 1$ without asymptotic infinitesimality or finite third moments, we prove the universal bound $\Delta(S_m/B_m, Z) \le C_1\,\tilde{\kappa}_m^{1/4}$ (sharp over the unconstrained class of all independent arrays, attained at $m = 1$), and $\Delta(S_m/B_m, Z) \le C(k, c_0)\,\tilde{\kappa}_m^{k/(3k+1)}$ under a $k$-block variance partition. Conversely, for every $k \ge 1$, combining $k$-fold copies of $Y_r$ with $k$-block Rademacher arrays shows that no uniform bound of order $\tilde{\kappa}_m^\gamma$ can hold under the $k$-block partition with $\gamma > \min(k/4, 1)$.
\end{abstract}

\section{Introduction}
\label{sec:intro}

Non-classical estimates in the central limit theorem, whose right-hand sides account for the closeness of the summands to normality, were developed in the multidimensional setting by Rotar'~\cite{rotar1978} and systematically through difference pseudomoments and ideal probability metrics by Zolotarev~\cite{zolotarev1997}. The one-dimensional functional $\kappa_1$ studied below is a truncated Rotar-type functional (hereafter called the \emph{truncated Rotar functional}) tailored to finite second moments; we do not claim that it coincides with a specific functional in~\cite{rotar1978}. In the i.i.d.\ setting, Mattner~\cite{mattner2024} recently established a real-space homogeneous degree-$1$ convolution inequality for Kolmogorov distances in terms of Wasserstein and Zolotarev $\zeta$-distances, yielding sharper Berry--Esseen bounds when summands are Zolotarev-close to normal. Other recent directions include quantitative Cram\'er--Wold bounds for multivariate Zolotarev distances~\cite{bobkov2026} and nonclassical Berry--Esseen inequalities for high-dimensional sub-Gaussian vectors~\cite{zhilova2020}, while the comparison of Kolmogorov and Wasserstein-1 distances through the boundedness of the Gaussian density is standard in Stein's method, see~\cite[Prop.~1.2(2)]{ross2011}. Within this landscape, the present paper does not develop a new real-space convolution inequality; rather, its specific scope is the truncated $L^2$-level functional $\kappa_1$ (and its collective-scale extension $\tilde{\kappa}_m$) under finite second moments alone, covering arbitrary non-i.i.d.\ and non-Feller independent arrays via elementary monotonicity/truncation arguments and Fourier smoothing.

In this paper, we determine the exact non-asymptotic comparison exponents relating the Kolmogorov distance $\Delta(X, Z)$ and the Wasserstein-1 distance $W_1(X, Z)$ to $\kappa_1(X)$ for standardized random variables under finite second moments alone, and prove non-asymptotic Kolmogorov upper and lower bounds for arbitrary independent sums $S_m/B_m$ ($m \ge 1$) under $\tilde{\kappa}_m$. Our main results are fourfold:
\begin{enumerate}
    \item Theorem~\ref{thm:w1_upper} proves the sharp upper bounds $\Delta(X, Z) \le (36\varphi(0)^3)^{1/4}\allowbreak\kappa_1(X)^{1/4}$ and $W_1(X, Z) \le \sqrt{8}\,\kappa_1(X)^{1/2}$ for every standardized random variable $X$ (via Lemma~\ref{lem:triangle_weight} and smooth truncation).
    \item Theorem~\ref{thm:sharp_lower} constructs a local variance-matched Gaussian surgery $Y_r$ attaining matching lower bounds of orders $\kappa_1^{1/4}$ and $\kappa_1^{1/2}$, proving that the minimax exponents $(\alpha^*, \beta^*) = (1/4, 1/2)$ are unimprovable.
    \item Theorem~\ref{thm:k_block_es} extends the Kolmogorov upper bound to arbitrary independent sums $S_m/B_m$ ($m \ge 1$) under $\tilde{\kappa}_m$ without third moments or asymptotic infinitesimality: $\Delta(S_m/B_m, Z) \le C_1\,\tilde{\kappa}_m^{1/4}$ universally, and $\Delta(S_m/B_m, Z) \le C(k, c_0)\,\tilde{\kappa}_m^{k/(3k+1)}$ under a $k$-block variance partition~(A) (via Lemma~\ref{lem:cf_ibp} and Esseen smoothing).
    \item Proposition~\ref{prop:k_block_lower} establishes explicit $k$-block lower bounds using $k$-fold copies of $Y_r$ and $k$-block Rademacher arrays, proving that no uniform bound of the form $C(k, c_0)\,\tilde{\kappa}_m^\gamma$ can hold under~(A) with $\gamma > \min(k/4, 1)$.
\end{enumerate}

In Section~\ref{sec:main_results}, we also record a conditional remark on $W_1$ for independent sums and formulate an open conjecture on whether the $k$-block exponent improves from $k/(3k+1)$ to the upper ceiling $\min(k/4, 1)$ under $\tilde{\kappa}_m$. Table~\ref{tab:comparison} positions our results alongside prior distance, pseudomoment, and convolution estimates across setting, moment assumptions, input functional, proof technique, and rates.

\begin{table}[ht]
\centering
\scriptsize
\setlength{\tabcolsep}{1.8pt}
\caption{Comparison of normal-approximation bounds by setting, moment assumptions, functional, and method.}
\label{tab:comparison}
\begin{tabular}{@{}lllll@{}}
\toprule
Reference / Result & Setting ($L^p$) & Input & Method & Bound / Rate \\
\midrule
Ross~\cite[Prop.~1.2(2)]{ross2011} & $m=1$, $L^1$ & $W_1$ & Monotonicity & $\Delta \le \sqrt{2\varphi(0)W_1}$ ($1/2$) \\
Rotar'~\cite{rotar1978} & $\mathbb{R}^d$, non-Feller, $L^2$ & Trunc.\ diff. & Smoothing & Non-classical CLT rates \\
Zolotarev~\cite{zolotarev1997} & Indep.\ sums, $L^s$ & $\zeta_s,\nu_s$ & Ideal metrics & Pseudomoment rates \\
Mattner~\cite{mattner2024} & i.i.d.\ sums, $L^3$/$\zeta$ & $W_1,\zeta$ & Real-space conv. & Sharper Berry--Esseen \\
Remark~\ref{rem:nu2} & $m=1$, $L^2$ & $\nu_2$ & Weight $|x|$ & $\Delta \lesssim \nu_2^{1/3},\, W_1 \lesssim \nu_2^{2/3}$ \\
Thms.~\ref{thm:w1_upper}--\ref{thm:sharp_lower} & $m=1$, $L^2$ & $\kappa_1$ & Weight $w$, $Y_r$ & $\Delta \lesssim \kappa_1^{1/4},\, W_1 \lesssim \kappa_1^{1/2}$ \\
Thm.~\ref{thm:k_block_es} (fixed $k$) & Non-Feller, $L^2$ & $\tilde{\kappa}_m$ & CF IBP + Esseen & $\Delta \le C(k,c_0)\tilde{\kappa}_m^{k/(3k+1)}$ \\
Prop.~\ref{prop:k_block_lower} (fixed $k$) & Non-Feller, $L^2$ & $\tilde{\kappa}_m$ & $Y_r^{\otimes k}$ + Radem. & Ceiling $\gamma \le \min(k/4, 1)$ \\
\bottomrule
\end{tabular}
\end{table}

\section{Setup and Standing Assumptions}
\label{sec:setup}

Let $(\Omega, \mathcal{F}, \mathbb{P})$ be a probability space supporting, for an integer $m \ge 1$, independent mean-zero random variables $X_1, \dots, X_m$ with finite variances $\sigma_j^2 := \mathbb{E}[X_j^2] \in (0, \infty)$. Set $S_m := \sum_{j=1}^m X_j$, $B_m^2 := \sum_{j=1}^m \sigma_j^2$, and $\theta_j := \sigma_j^2 / B_m^2$, with $\theta_{\max} := \max_{1 \le j \le m} \theta_j$. Let $Z \sim \mathcal{N}(0,1)$ have distribution function $\Phi$ and density $\varphi(x) := (2\pi)^{-1/2}e^{-x^2/2}$, and write $F_X(x) := \mathbb{P}(X \le x)$ for any real-valued random variable $X$.

Let $\mathcal{S}_2$ denote the class of all standardized real-valued random variables $X$ ($\mathbb{E}[X]=0$, $\operatorname{Var}(X)=1$). For $X \in \mathcal{S}_2$, we measure its closeness to $Z$ in the Kolmogorov metric $\Delta(X, Z) := \sup_{x \in \mathbb{R}} |F_X(x) - \Phi(x)|$ and the Wasserstein-1 metric $W_1(X, Z) := \int_{\mathbb{R}} |F_X(x) - \Phi(x)|\,dx$ (finite by $\mathbb{E}|X| \le 1 < \infty$). Let $w(x) := x^2\mathbf{1}_{\{|x|\le 1\}} + |x|\mathbf{1}_{\{|x|>1\}}$. The \emph{truncated Rotar functional} is defined by
\begin{align*}
\kappa_1(X) &:= \int_{\mathbb{R}} w(x)\,|F_X(x) - \Phi(x)|\,dx \\
&\phantom{:}= \int_{|x| \le 1} x^2 |F_X(x) - \Phi(x)|\,dx + \int_{|x| > 1} |x|\,|F_X(x) - \Phi(x)|\,dx.
\end{align*}
The truncation threshold $|x| = 1$ is a normalization convention tied to unit variance $\operatorname{Var}(X) = 1$; replacing it by any fixed cutoff $R > 0$ alters the numerical prefactors below but leaves the sharp exponents unchanged.
Using $|F_X(x) - \Phi(x)| \le \mathbb{P}(X > x) + \mathbb{P}(Z > x)$ for $x > 0$ (and $|F_X(x) - \Phi(x)| \le \mathbb{P}(X \le x) + \mathbb{P}(Z \le x)$ for $x < 0$) together with Tonelli's theorem, every $X \in \mathcal{S}_2$ satisfies the universal bound
\[
\kappa_1(X) \le \int_{\mathbb{R}} |x|\,|F_X(x) - \Phi(x)|\,dx \le \frac{1}{2}\big(\mathbb{E}[X^2] + \mathbb{E}[Z^2]\big) = 1.
\]

For independent sums ($m \ge 1$), the \emph{collective-scale truncated Rotar functional} is
\begin{align*}
\tilde{\kappa}_m := \sum_{j=1}^m \bigg( &\theta_j^{3/2} \int_{|u| \le \theta_j^{-1/2}} u^2 |F_{X_j/\sigma_j}(u) - \Phi(u)|\,du \\
&+ \theta_j \int_{|u| > \theta_j^{-1/2}} |u|\,|F_{X_j/\sigma_j}(u) - \Phi(u)|\,du \bigg),
\end{align*}
which reduces to $\tilde{\kappa}_1 = \kappa_1(X_1/\sigma_1)$ when $m = 1$.

For multi-summand statements we refer to the following assumption (all summands have finite positive variances, as in the first paragraph of this section):
\begin{enumerate}
    \item[(A)] \emph{$k$-block variance partition:} For a fixed integer $1 \le k \le m$ and $c_0 \in (0, 1/k]$, $\{1, \dots, m\}$ admits a partition into $k$ nonempty blocks $I_1, \dots, I_k$ such that $\Theta_b := \sum_{j \in I_b} \theta_j \ge c_0$ for all $1 \le b \le k$.
\end{enumerate}

\section{Main Results}
\label{sec:main_results}

For $r \in (0, 1/5]$, define the \emph{local variance-matched Gaussian surgery} $Y_r$ on an enlarged probability space carrying $Z \sim \mathcal{N}(0,1)$ and an independent symmetric Rademacher variable $\xi \in \{-1, +1\}$ ($\mathbb{P}(\xi = \pm 1) = 1/2$) by
\[
Y_r := Z\,\mathbf{1}_{\{|Z| > 2r\}} + \sigma_r \xi\,\mathbf{1}_{\{|Z| \le 2r\}}, \qquad \sigma_r^2 := \mathbb{E}[Z^2 \mid |Z| \le 2r].
\]

\begin{theorem}[Sharp Kolmogorov and $W_1$ Upper Bounds]
\label{thm:w1_upper}
For every standardized random variable $X \in \mathcal{S}_2$,
\begin{align*}
\Delta(X, Z) &\le (36\,\varphi(0)^3)^{1/4}\,\kappa_1(X)^{1/4}, \\
W_1(X, Z) &\le C_{W_1}\,\kappa_1(X)^{1/2} \le \sqrt{8}\,\kappa_1(X)^{1/2},
\end{align*}
where $C_{W_1} := 1 + \frac{2}{3\sqrt{3}}\,A^{3/2} \approx 2.6394$ with $A := 12^{1/3}(36\,\varphi(0)^3)^{1/6} \approx 2.6276$. (Here ``sharp'' refers to the exponents $1/4$ and $1/2$, not the numerical prefactors.)
\end{theorem}

\begin{theorem}[Minimax-Order Lower Bounds]
\label{thm:sharp_lower}
For every $r \in (0, 1/5]$, the local variance-matched surgery $Y_r$ belongs to $\mathcal{S}_2$ ($\mathbb{E}[Y_r] = 0$, $\operatorname{Var}(Y_r) = 1$) and satisfies as $r \to 0^+$:
\begin{gather*}
\kappa_1(Y_r) = \Theta(r^4), \\
\Delta(Y_r, Z) = \Theta\big(\kappa_1(Y_r)^{1/4}\big), \qquad W_1(Y_r, Z) = \Theta\big(\kappa_1(Y_r)^{1/2}\big).
\end{gather*}
Combined with Theorem~\ref{thm:w1_upper}, there exist universal constants $0 < c_1 \le c_2$ and $0 < c_3 \le c_4$ such that for all $\eta \in (0, 1]$,
\begin{align*}
c_1 \eta^{1/4} &\le \sup_{\substack{X \in \mathcal{S}_2 \\ \kappa_1(X) \le \eta}} \Delta(X, Z) \le c_2 \eta^{1/4}, \\
c_3 \eta^{1/2} &\le \sup_{\substack{X \in \mathcal{S}_2 \\ \kappa_1(X) \le \eta}} W_1(X, Z) \le c_4 \eta^{1/2}.
\end{align*}
\end{theorem}

\begin{theorem}[Multi-Summand and $k$-Block Kolmogorov Bounds under $\tilde{\kappa}_m$]
\label{thm:k_block_es}
Let $X_1, \dots, X_m$ ($m \ge 1$) be independent mean-zero random variables with finite positive variances $\sigma_j^2 \in (0, \infty)$.
\begin{enumerate}
    \item[(i)] \emph{Universal multi-summand bound ($k = 1$):} Without any Feller or third-moment assumption,
    \[
    \Delta(S_m / B_m, Z) \le C_1\,\tilde{\kappa}_m^{1/4}, \qquad C_1 := \frac{7}{3\pi} + \frac{24}{\pi\sqrt{2\pi}} \approx 3.7904.
    \]
    Combined with Theorem~\ref{thm:sharp_lower} ($m = 1$), the exponent $\alpha^* = 1/4$ is minimax exact over the unconstrained class of all independent arrays (i.e., without an upper bound on $\theta_{\max}$); for arrays with $\theta_{\max} \le \varepsilon$ small, the sharp exponent remains open.
    \item[(ii)] \emph{$k$-block non-Feller improvement ($k \ge 1$; strict exponent gain for $k \ge 2$):} Under Assumption~(A) (a $k$-block variance partition with $\Theta_b \ge c_0 > 0$),
    \[
    \Delta(S_m / B_m, Z) \le C(k, c_0)\,\tilde{\kappa}_m^{\frac{k}{3k+1}},
    \]
    where
    \[
    C(k, c_0) := \frac{3^k - 2^k - 1}{2}\left(\frac{1}{\sqrt{2\pi}\,c_0^{3/2}} + \frac{4}{\pi c_0}\right) + \frac{2}{\pi k^k}\left(\frac{1}{6k} + \frac{2^{2k-1}}{2k}\right) + \frac{24}{\pi\sqrt{2\pi}},
    \]
    which satisfies $C(1, c_0) = C_1$ and therefore reduces to~(i) when $k = 1$.
\end{enumerate}
\end{theorem}

At $m = 1$, Theorem~\ref{thm:k_block_es}(i) gives $C_1 \approx 3.7904$, which is larger than $(36\varphi(0)^3)^{1/4} \approx 1.230$ in Theorem~\ref{thm:w1_upper} and thus does not sharpen the single-variable bound. Moreover, the prefactor $C(k, c_0)$ grows exponentially in $k$ (at rate $\asymp 3^k c_0^{-3/2}$), so Theorem~\ref{thm:k_block_es}(ii) is intended for fixed moderate $k$ rather than $k \to \infty$.

\begin{proposition}[$k$-Block Lower Bounds and Exponent Ceiling under~(A)]
\label{prop:k_block_lower}
Let $k \ge 1$ be a fixed integer and set $\varphi_* := \varphi(2/5) \approx 0.3683$.
\begin{enumerate}
    \item[(i)] \emph{Atomic $k$-block lower bound:} For every $\eta \in (0, 1]$, there exists an independent array of $m = k$ i.i.d.\ summands $X_1, \dots, X_k \sim Y_r$ (with $r \in (0, 1/5]$) satisfying Assumption~(A) with $c_0 = 1/k$, such that $\tilde{\kappa}_k \le \eta$ and
    \[
    \Delta(S_k / B_k, Z) \ge \frac{(4\varphi_*/5)^k}{2(k+1)}\,\eta^{k/4}.
    \]
    \item[(ii)] \emph{Linear ceiling:} For every integer $\ell \ge 1$, the i.i.d.\ Rademacher array of length $m = k\ell$ split into $k$ equal blocks of size $\ell$ satisfies Assumption~(A) with $c_0 = 1/k$, $\tilde{\kappa}_m = (c_R + o(1))\,m^{-1/2}$, and $\Delta(S_m/B_m, Z) \ge (2\pi m)^{-1/2}(1 + o(1))$ as $\ell \to \infty$, where $F_R$ is the Rademacher distribution function and $c_R := \int_{\mathbb{R}} u^2|F_R(u) - \Phi(u)|\,du \approx 0.558$.
\end{enumerate}
Consequently, for fixed $k \ge 1$ and $c_0 = 1/k$, no inequality of the form $\Delta(S_m/B_m, Z) \le C(k, c_0)\,\tilde{\kappa}_m^\gamma$ can hold uniformly over all independent arrays satisfying~(A) with $\gamma > \min(k/4, 1)$.
\end{proposition}

\begin{remark}[Relation to the second difference pseudomoment]
\label{rem:nu2}
For $s > 0$ the difference pseudomoment is $\nu_s(X) := \int_{\mathbb{R}} |x|^{s-1}|F_X(x) - \Phi(x)|\,dx$. By Section~\ref{sec:setup}, $\kappa_1 \le \nu_2 \le 1$ on $\mathcal{S}_2$, so inserting $\kappa_1 \le \nu_2$ into Theorem~\ref{thm:w1_upper} yields $\Delta \lesssim \nu_2^{1/4}$ and $W_1 \lesssim \nu_2^{1/2}$. However, those exponents are suboptimal in $\nu_2$: the weight $w$ vanishes to second order at the origin, whereas $|x|$ vanishes only to first order. Indeed, repeating Step~1 of Theorem~\ref{thm:w1_upper} with weight $|x|$ gives $\nu_2 \ge L\int_0^a (a-t)|x_0+t|\,dt = L a^3 \int_0^1 (1-u)|u-c|\,du \ge \frac{2-\sqrt{2}}{6} L a^3$ (attained at $c = 1 - 1/\sqrt{2}$), hence $\Delta \le \big(\frac{6\varphi(0)^2}{2-\sqrt{2}}\big)^{1/3}\nu_2^{1/3} \approx 1.177\,\nu_2^{1/3}$; similarly, using $1 \le (1 - |x|/\rho)_+ + |x|/\rho$ gives $W_1 \le \rho\Delta + \nu_2/\rho$ and (for $\Delta > 0$, the case $\Delta = 0$ being trivial) optimizing at $\rho = (\nu_2/\Delta)^{1/2}$ yields $W_1 \le 2\,\Delta^{1/2}\nu_2^{1/2} \lesssim \nu_2^{2/3}$. More generally, weights behaving like $|x|^p$ near $0$ lead to exponents $\big(\frac{1}{p+2}, \frac{2}{p+2}\big)$, recovering $(1/2, 1)$ for $p=0$ (Ross~\cite[Prop.~1.2(2)]{ross2011}), $(1/3, 2/3)$ for $p=1$ ($\nu_2$), and $(1/4, 1/2)$ for $p=2$ ($\kappa_1$).
\end{remark}

\begin{remark}[Conditional lift to independent sums $m \ge 2$]
\label{rem:lift}
For independent summands with finite variances, $S_m/B_m \in \mathcal{S}_2$, so Theorem~\ref{thm:w1_upper} yields $\Delta(S_m/B_m, Z) \le (36\varphi(0)^3 C_0)^{1/4}\tilde{\kappa}_m^{1/4}$ and $W_1(S_m/B_m, Z) \le \sqrt{8 C_0}\,\tilde{\kappa}_m^{1/2}$ on any class of arrays on which a \emph{universal} comparison $\kappa_1(S_m/B_m) \le C_0\tilde{\kappa}_m$ holds, with $C_0 > 0$ independent of $m$ and of the summand laws. For $m = 1$ the comparison holds with $C_0 = 1$; we do not know whether it holds on any non-trivial class with $m \ge 2$, so this remark is an implication, not a result about general sums.

Even when the comparison holds, the exponent $1/4$ is generally not sharp for sums. For i.i.d.\ Rademacher summands, $\theta_j = 1/m$ and
\[
\tilde{\kappa}_m = m^{-1/2}\int_{|u| \le \sqrt{m}} u^2|F_R(u) - \Phi(u)|\,du + \int_{|u| > \sqrt{m}} |u|\,|F_R(u) - \Phi(u)|\,du,
\]
where $F_R$ is the Rademacher distribution function. Here $c_R := \int_{\mathbb{R}} u^2|F_R - \Phi|\,du < \infty$ and the second integral is $\mathcal{O}(e^{-m/2})$, so $\sqrt{m}\,\tilde{\kappa}_m \to c_R \approx 0.558$. On the other hand, $S_m/\sqrt{m}$ has an atom of mass $\binom{m}{\lfloor m/2 \rfloor}2^{-m} \sim \sqrt{2/(\pi m)}$ (at $0$ for even $m$, at $\pm m^{-1/2}$ for odd $m$; Stirling), so $\Delta(S_m/\sqrt{m}, Z) \ge \frac{1}{2}\cdot\text{atom} \sim (2\pi m)^{-1/2}$, while the classical Berry--Esseen theorem gives $\Delta \lesssim m^{-1/2}$. Hence $\Delta \asymp m^{-1/2}$ whereas $\tilde{\kappa}_m^{1/4} \asymp m^{-1/8}$.
\end{remark}

\begin{conjecture}[$k$-Block Phase Transition under $\tilde{\kappa}_m$]
\label{conj:k_block_phase}
Under~(A), there exists a constant $C_*(k, c_0) > 0$ depending only on $(k, c_0)$ such that
\[
\Delta(S_m / B_m, Z) \le C_*(k, c_0)\,\tilde{\kappa}_m^{\min(k/4, 1)}.
\]
By Proposition~\ref{prop:k_block_lower}, the exponent $\min(k/4, 1)$ cannot be improved for any $k \ge 1$; in particular, for $k \ge 4$, the Kolmogorov rate would saturate at the linear order $\mathcal{O}(\tilde{\kappa}_m)$ even in non-Feller regimes.
\end{conjecture}

\section{Proofs}
\label{sec:proofs}

We first isolate the deterministic weighted-triangle lower bound used in Step~1 of Theorem~\ref{thm:w1_upper}.

\begin{lemma}[Weighted-triangle boundary-crossing bound]
\label{lem:triangle_weight}
Let $w(x) := x^2\mathbf{1}_{\{|x|\le 1\}} + |x|\mathbf{1}_{\{|x|>1\}}$. For every $a \in (0, 3/2)$ and every $x_0 \in \mathbb{R}$,
\[
I(x_0, a) := \int_0^a (a - t)\,w(x_0 + t)\,dt \ge \frac{a^4}{36}.
\]
\end{lemma}

\begin{proof}
We consider four exhaustive cases for the interval $[x_0, x_0 + a]$ (noting $a < 3/2 < 2$, so $[x_0, x_0 + a]$ cannot contain both $-1$ and $+1$):
\begin{enumerate}
    \item \emph{$[x_0, x_0 + a] \subset [-1, 1]$:} Here $w(x_0 + t) = (x_0 + t)^2$. Substituting $t = a u$ and $c := -x_0 / a$ gives
    \[
    I(x_0, a) = a^4 \int_0^1 (1-u)(u-c)^2\,du = a^4\Big(\frac{1}{2}\Big(c - \frac{1}{3}\Big)^2 + \frac{1}{36}\Big) \ge \frac{a^4}{36}.
    \]
    \item \emph{$x_0 \ge 1$ or $x_0 + a \le -1$:} Here $w(x_0 + t) \ge 1$ on $[0, a]$, so $I(x_0, a) \ge \int_0^a (a-t)\,dt = \frac{a^2}{2} \ge \frac{a^4}{36}$ since $a^2 < 9/4 < 18$.
    \item \emph{$x_0 < -1 < x_0 + a < 1$:} Set $u := -1 - x_0 \in (0, a)$ and $v := a - u \in (0, a)$. Using $w(x_0 + t) \ge 1$ on $[0, u]$ and $w(x_0 + t) = (-1 + t - u)^2$ on $[u, a]$ gives
    \[
    I(x_0, a) \ge J_C(a, u) := \int_0^u (a - t)\,dt + \int_u^a (a - t)\big(1 - (t - u)\big)^2\,dt.
    \]
    Differentiating with respect to $u$ yields $\frac{\partial J_C}{\partial u} = \frac{1}{3}v^2(3 - v) > 0$ because $0 < v < a < 3/2 < 3$. Hence $J_C(a, u) \ge J_C(a, 0) = I(-1, a) \ge a^4/36$ by Case~1 (since $[-1, -1+a] \subset [-1, 1]$).
    \item \emph{$-1 < x_0 < 1 < x_0 + a$:} Set $s := 1 - x_0 \in (0, a)$. Using $w(x_0 + t) = (1 - s + t)^2$ on $[0, s]$ and $w(x_0 + t) \ge 1$ on $[s, a]$ gives
    \[
    I(x_0, a) \ge J_D(a, s) := \int_0^s (a - t)(1 - s + t)^2\,dt + \int_s^a (a - t)\,dt.
    \]
    Differentiating with respect to $s$ yields
    \[
    \frac{\partial J_D}{\partial s} = -\frac{s}{3}\big(3a(2 - s) - s(3 - s)\big).
    \]
    Since $0 < s < a < 3/2$, we have $2 - s > 0$ and $3a(2 - s) - s(3 - s) \ge 3s(2 - s) - s(3 - s) = s(3 - 2s) > 0$, so $\frac{\partial J_D}{\partial s} < 0$. Hence $J_D(a, s) \ge J_D(a, a) = I(1 - a, a) \ge a^4/36$ by Case~1 (since $[1-a, 1] \subset [-1, 1]$). \qedhere
\end{enumerate}
\end{proof}

\begin{proof}[Proof of Theorem~\ref{thm:w1_upper}]
Let $X \in \mathcal{S}_2$, and set $g(x) := |F_X(x) - \Phi(x)|$, $d_K := \Delta(X, Z)$, $\kappa_1 := \kappa_1(X)$, and $L := \varphi(0) = (2\pi)^{-1/2}$. If $\kappa_1 = 0$, then $w(x)g(x) = 0$ almost everywhere; since $w(x) > 0$ for all $x \ne 0$, it follows that $F_X = \Phi$ almost everywhere and hence everywhere by right-continuity of $F_X$ and continuity of $\Phi$, giving $d_K = W_1(X, Z) = 0$. Similarly, if $d_K = 0$ then $F_X \equiv \Phi$ and both bounds are trivial. Assume henceforth that $d_K > 0$ and $\kappa_1 > 0$.

\emph{Step 1 (Cantelli bound and Kolmogorov upper bound):} For $x > 0$ and $u \ge 0$, Markov's inequality applied to $(X + u)^2$ gives $\mathbb{P}(X \ge x) \le \mathbb{E}[(X + u)^2]/(x + u)^2 = (1 + u^2)/(x + u)^2$, and choosing $u = 1/x$ yields $\mathbb{P}(X \ge x) \le (1 + x^2)^{-1}$ (Cantelli's inequality). Applying this to $-X$, for every $x \ge 0$ we have $1 - F_X(x) \le (1 + x^2)^{-1}$ and $F_X(-x) \le (1 + x^2)^{-1}$ (the case $x = 0$ is trivial). Consequently, for $x \ge 0$,
\[
-\Phi(-x) \le \Phi(x) - F_X(x) = (1 - F_X(x)) - \Phi(-x) \le \frac{1}{1+x^2} - \Phi(-x),
\]
and symmetrically for $x \le 0$. For $x \in [0, 1]$, using $(1 + x^2)^{-1} \le 1 - x^2/2$ and $\Phi(-x) = \frac{1}{2} - \int_0^x \varphi(t)\,dt \ge \frac{1}{2} - L x$ gives $(1 + x^2)^{-1} - \Phi(-x) \le \frac{1}{2} + L x - \frac{x^2}{2} \le \frac{1}{2} + \frac{L^2}{2} = \frac{1}{2} + \frac{1}{4\pi}$; for $x > 1$, $(1 + x^2)^{-1} < \frac{1}{2}$. Since $\Phi(-x) \le \frac{1}{2}$ for all $x \ge 0$, we obtain the analytic bound
\[
d_K \le \frac{1}{2} + \frac{1}{4\pi} \approx 0.5796,
\qquad
a := \frac{d_K}{L} \le \sqrt{2\pi}\Big(\frac{1}{2} + \frac{1}{4\pi}\Big) \approx 1.4528 < \frac{3}{2},
\]
which verifies the hypothesis $a < 3/2$ of Lemma~\ref{lem:triangle_weight} (the exact threshold at which the Case~1 minimizer $[-a/3, 2a/3]$ remains inside $[-1, 1]$).

For any $\delta \in (0, d_K)$, choose $x_0 \in \mathbb{R}$ with $|F_X(x_0) - \Phi(x_0)| > d_K - \delta$, and set $a_\delta := (d_K - \delta)/L \in (0, 3/2)$. If $F_X(x_0) > \Phi(x_0)$, monotonicity of $F_X$ and $L$-Lipschitz continuity of $\Phi$ give
\[
g(x_0 + t) \ge F_X(x_0) - \Phi(x_0 + t) > (d_K - \delta) - L t = L(a_\delta - t), \qquad t \in [0, a_\delta],
\]
whence $\kappa_1 \ge L \int_0^{a_\delta} (a_\delta - t)\,w(x_0 + t)\,dt = L\,I(x_0, a_\delta) \ge L a_\delta^4 / 36$ by Lemma~\ref{lem:triangle_weight}. If instead $F_X(x_0) < \Phi(x_0)$, applying the same argument on $[x_0 - a_\delta, x_0]$ and substituting $y = -x$ (using $w(-x) = w(x)$) yields $\kappa_1 \ge L\,I(-x_0, a_\delta) \ge L a_\delta^4 / 36$. Thus $\kappa_1 \ge (d_K - \delta)^4 / (36 L^3)$. Letting $\delta \downarrow 0$ proves
\[
d_K \le (36 L^3)^{1/4}\,\kappa_1^{1/4} = (36\,\varphi(0)^3)^{1/4}\,\kappa_1^{1/4}.
\]

\emph{Step 2 (Sharp Wasserstein-1 upper bound):} Write $\kappa_1 = \kappa_{1,\le 1} + \kappa_{1,>1}$ with $\kappa_{1,\le 1} := \int_{|x|\le 1} x^2 g(x)\,dx = (1 - \lambda)\kappa_1$ and $\kappa_{1,>1} := \int_{|x|>1} |x|g(x)\,dx = \lambda\kappa_1$ for $\lambda \in [0, 1]$. For any $\rho > 0$, using $1 \le (1 - x^2/\rho^2)_+ + x^2/\rho^2$ and $g(x) \le d_K$,
\[
\int_{|x| \le 1} g(x)\,dx \le d_K \int_{-\rho}^{\rho}\Big(1 - \frac{x^2}{\rho^2}\Big)\,dx + \frac{\kappa_{1,\le 1}}{\rho^2} = \frac{4}{3}\rho\,d_K + \frac{\kappa_{1,\le 1}}{\rho^2}.
\]
Choosing $\rho := \big(\frac{3\kappa_{1,\le 1}}{2 d_K}\big)^{1/3}$ (with the bound trivial if $\kappa_{1,\le 1} = 0$) and substituting Step~1 gives
\begin{align*}
\int_{|x| \le 1} g(x)\,dx &\le 12^{1/3} d_K^{2/3}\kappa_{1,\le 1}^{1/3} \le A(1 - \lambda)^{1/3}\kappa_1^{1/2}, \\
A &:= 12^{1/3}(36 L^3)^{1/6} \approx 2.6276.
\end{align*}
On $\{|x| > 1\}$, since $\kappa_1 \le 1$, we have $\int_{|x| > 1} g(x)\,dx \le \kappa_{1,>1} = \lambda\kappa_1 \le \lambda\kappa_1^{1/2}$. Summing both regions and maximizing $h(\lambda) := A(1 - \lambda)^{1/3} + \lambda$ over $\lambda \in [0, 1]$ (stationary point $1 - \lambda = (A/3)^{3/2}$) gives
\[
W_1(X, Z) \le \max_{\lambda \in [0, 1]} h(\lambda)\,\kappa_1^{1/2} = \Big(1 + \frac{2}{3\sqrt{3}}\,A^{3/2}\Big)\kappa_1^{1/2} = C_{W_1}\,\kappa_1^{1/2} \le \sqrt{8}\,\kappa_1^{1/2},
\]
since $C_{W_1} \approx 2.6394 < 2.8284 \approx \sqrt{8}$.
\end{proof}

\begin{proof}[Proof of Theorem~\ref{thm:sharp_lower}]
Fix $r \in (0, 1/5]$ and set $p_0 := \mathbb{P}(|Z| \le 2r) = 2\Phi(2r) - 1 > 0$. By definition,
\[
\sigma_r^2 = \frac{1}{p_0}\int_{-2r}^{2r} x^2 \varphi(x)\,dx \in (0, 4r^2).
\]
As $r \to 0^+$, expanding $\varphi(x) = \varphi(0) + \mathcal{O}(x^2)$ yields $p_0 = 4\varphi(0)r + \mathcal{O}(r^3)$ and $\sigma_r^2 = \frac{4}{3}r^2 + \mathcal{O}(r^4)$, hence $\sigma_r = \frac{2}{\sqrt{3}}r + \mathcal{O}(r^3)$.

By symmetry of $Z$ and $\xi$, $\mathbb{E}[Y_r] = 0$. By independence of $\xi$ and $Z$,
\begin{align*}
\operatorname{Var}(Y_r) &= p_0 \sigma_r^2 + \int_{|x| > 2r} x^2 \varphi(x)\,dx \\
&= \int_{-2r}^{2r} x^2 \varphi(x)\,dx + \int_{|x| > 2r} x^2 \varphi(x)\,dx = \mathbb{E}[Z^2] = 1,
\end{align*}
so $Y_r \in \mathcal{S}_2$. Since $0 < \sigma_r < 2r$ and $Y_r$ removes all Gaussian mass from $(-2r, 2r)$ while placing two atoms of mass $p_0/2$ at $\pm\sigma_r$ (noting $\Phi(-2r) + p_0/2 = 1/2$ and $\Phi(-2r) + p_0 = \Phi(2r)$), its distribution function has the explicit piecewise form
\[
F_{Y_r}(x) =
\begin{cases}
\Phi(x), & |x| \ge 2r,\\
\Phi(-2r), & x \in (-2r, -\sigma_r),\\
1/2, & x \in [-\sigma_r, \sigma_r),\\
\Phi(2r), & x \in [\sigma_r, 2r).
\end{cases}
\]
In particular, since $2r \le 2/5 < 1$, the difference $|F_{Y_r}(x) - \Phi(x)|$ is supported on $[-2r, 2r]$, where $|F_{Y_r}(x) - \Phi(x)| \le p_0 = \Theta(r)$ and $x^2 \le 4r^2$. Integrating over $[-2r, 2r]$ gives
\begin{gather*}
\kappa_1(Y_r) \le \int_{-2r}^{2r} x^2 p_0\,dx = \frac{16}{3} p_0 r^3 = \mathcal{O}(r^4), \\
\Delta(Y_r, Z) \le p_0 = \mathcal{O}(r), \qquad W_1(Y_r, Z) \le 4r p_0 = \mathcal{O}(r^2).
\end{gather*}
For the matching lower bounds, since $\sigma_r / r \to 2/\sqrt{3} < 3/2$, for all sufficiently small $r > 0$ the interval $[\sigma_r, 3r/2] \subset (0, 2r)$ has length $\Theta(r)$; on this interval $F_{Y_r}(x) = \Phi(2r)$ and $\Phi(x) \le \Phi(3r/2)$, so $|F_{Y_r}(x) - \Phi(x)| \ge \Phi(2r) - \Phi(3r/2) \ge \varphi(2r)\frac{r}{2} = \Omega(r)$ and $x^2 \ge \sigma_r^2 = \Omega(r^2)$, giving $\kappa_1(Y_r) = \Omega(r^4)$ and hence $\kappa_1(Y_r) = \Theta(r^4)$. At $x = \sigma_r$, $F_{Y_r}$ has a jump of size $p_0/2$ while $\Phi$ is continuous, so
\[
\Delta(Y_r, Z) \ge \frac{1}{2}\big(F_{Y_r}(\sigma_r) - F_{Y_r}(\sigma_r^-)\big) = \frac{p_0}{4} = \Omega(r),
\]
whence $\Delta(Y_r, Z) = \Theta(r) = \Theta(\kappa_1(Y_r)^{1/4})$. On $[\sigma_r/2, \sigma_r) \subset [-\sigma_r, \sigma_r)$, the piecewise formula above gives $F_{Y_r}(x) = 1/2 = \Phi(0)$, so $\Phi(x) - F_{Y_r}(x) = \Phi(x) - \Phi(0) \ge \varphi(2r)\sigma_r/2 = \Omega(r)$ over $[\sigma_r/2, \sigma_r)$ (an interval of length $\sigma_r/2 = \Omega(r)$), giving $W_1(Y_r, Z) = \Omega(r^2)$ and hence $W_1(Y_r, Z) = \Theta(r^2) = \Theta(\kappa_1(Y_r)^{1/2})$.

Finally, we make the lower bounds uniform in $\eta$. All of the following hold for \emph{every} $r \in (0, 1/5]$ (so $2r \le 2/5$), not only as $r \to 0^+$. Since $\varphi$ is decreasing on $[0, 2r]$,
\[
4r\,\varphi(2r) \le p_0 \le 4r\,\varphi(0), \qquad \varphi(2r) \ge \varphi(2/5) =: \varphi_*\ (\approx 0.368).
\]
Hence
\begin{align*}
\kappa_1(Y_r) &\le \tfrac{16}{3}p_0 r^3 \le C_\kappa r^4, \qquad C_\kappa := \tfrac{64}{3}\varphi(0), \\
\Delta(Y_r, Z) &\ge p_0/4 \ge \varphi_*\, r, \\
\sigma_r^2 &= \frac{1}{p_0}\int_{-2r}^{2r} x^2\varphi(x)\,dx \ge \frac{\varphi(2r)\cdot\frac{16}{3}r^3}{4r\varphi(0)} \ge \frac{4}{3}\frac{\varphi_*}{\varphi(0)}\,r^2, \\
W_1(Y_r, Z) &\ge \int_{\sigma_r/2}^{\sigma_r}\big(\Phi(x) - \Phi(0)\big)\,dx \ge \frac{\sigma_r}{2}\cdot\frac{\sigma_r}{2}\,\varphi_* \ge \frac{\varphi_*^2}{3\varphi(0)}\,r^2.
\end{align*}
Here we used $\Phi(x) - \Phi(0) \ge x\varphi(x) \ge \frac{\sigma_r}{2}\varphi_*$ on $[\sigma_r/2, \sigma_r)$, because $\sigma_r < 2r$.

Given $\eta \in (0, 1]$, we proceed in four steps:
\begin{enumerate}
    \item \emph{Parameter choice:} Put $r(\eta) := \min\{1/5,\, (\eta / C_\kappa)^{1/4}\} \in (0, 1/5]$.
    \item \emph{Admissibility:} Since $r(\eta) \le 1/5$ and $r(\eta) \le (\eta/C_\kappa)^{1/4}$, the uniform upper bound above gives $\kappa_1(Y_{r(\eta)}) \le C_\kappa r(\eta)^4 \le \eta$, so $Y_{r(\eta)} \in \mathcal{S}_2$ is admissible in the minimax suprema.
    \item \emph{Role of $C_\kappa^{-1/4} > 1/5$:} Direct evaluation gives $C_\kappa = \frac{64}{3}\varphi(0) \approx 8.5108$, hence $C_\kappa^{-1/4} \approx 0.5855 > 1/5$. Because $\eta \in (0, 1]$ implies $\eta^{1/4} \le 1$, both branches of the minimum satisfy $1/5 \ge \eta^{1/4}/5$ and $(\eta/C_\kappa)^{1/4} = C_\kappa^{-1/4}\eta^{1/4} > \eta^{1/4}/5$, so $r(\eta) \ge \eta^{1/4}/5$ uniformly for all $\eta \in (0, 1]$.
    \item \emph{Minimax conclusion:} Substituting $r(\eta) \ge \eta^{1/4}/5$ into the uniform lower bounds yields
    \[
    \sup_{\substack{X \in \mathcal{S}_2 \\ \kappa_1(X) \le \eta}} \Delta(X, Z) \ge \tfrac{\varphi_*}{5}\,\eta^{1/4}, \qquad
    \sup_{\substack{X \in \mathcal{S}_2 \\ \kappa_1(X) \le \eta}} W_1(X, Z) \ge \tfrac{\varphi_*^2}{75\,\varphi(0)}\,\eta^{1/2},
    \]
    so $c_1 = \varphi_*/5 \approx 0.0737$ and $c_3 = \varphi_*^2/(75\varphi(0)) \approx 0.0045$ hold uniformly on $(0, 1]$ (these prefactors are conservative for $\eta > C_\kappa/5^4 \approx 0.0136$, where $r(\eta) = 1/5$ is capped). Combining these with the upper bounds of Theorem~\ref{thm:w1_upper} ($c_2 = (36\varphi(0)^3)^{1/4}$, $c_4 = C_{W_1}$) confirms that the exponents $(\alpha^*, \beta^*) = (1/4, 1/2)$ are minimax exact.
\end{enumerate}
\end{proof}

\begin{lemma}[Second-moment CF integration by parts]
\label{lem:cf_ibp}
Let $Y$ be a real-valued random variable with $\mathbb{E}[Y] = 0$ and $\operatorname{Var}(Y) = \theta \in (0, \infty)$, let $Z_\theta \sim \mathcal{N}(0, \theta)$ have CDF $\Phi_\theta(x) := \Phi(x/\sqrt{\theta})$, and put $D(x) := F_Y(x) - \Phi_\theta(x)$. Then:
\begin{enumerate}
    \item[(i)] $D, x D \in L^1(\mathbb{R})$, with $\int_{\mathbb{R}} |D(x)|\,dx \le 2\sqrt{\theta}$ and $\int_{\mathbb{R}} |x|\,|D(x)|\,dx \le \theta$;
    \item[(ii)] $\int_{\mathbb{R}} D(x)\,dx = 0$ and $\int_{\mathbb{R}} x D(x)\,dx = 0$;
    \item[(iii)] for every $t \in \mathbb{R}$,
    \[
    \varphi_Y(t) - e^{-\theta t^2/2} = -it \int_{\mathbb{R}} \big(e^{itx} - 1 - itx\big)\,D(x)\,dx,
    \]
    and consequently
    \[
    |\varphi_Y(t) - e^{-\theta t^2/2}| \le \Big(\frac{|t|^3}{2} + 2t^2\Big)\int_{\mathbb{R}} w(x)\,|D(x)|\,dx.
    \]
\end{enumerate}
\end{lemma}

\begin{proof}
For $x > 0$, $D(x) = \mathbb{P}(Z_\theta > x) - \mathbb{P}(Y > x)$, so $|D(x)| \le \mathbb{P}(Y > x) + \mathbb{P}(Z_\theta > x)$; for $x < 0$, $D(x) = \mathbb{P}(Y \le x) - \mathbb{P}(Z_\theta \le x)$, so $|D(x)| \le \mathbb{P}(Y \le x) + \mathbb{P}(Z_\theta \le x)$. Applying Tonelli's theorem to each nonnegative tail integral yields
\begin{align*}
\int_{\mathbb{R}} |D(x)|\,dx &\le \mathbb{E}|Y| + \mathbb{E}|Z_\theta| \le 2\sqrt{\theta} < \infty, \\
\int_{\mathbb{R}} |x|\,|D(x)|\,dx &\le \frac{1}{2}\big(\mathbb{E}[Y^2] + \mathbb{E}[Z_\theta^2]\big) = \theta < \infty,
\end{align*}
proving~(i). Because all four half-line tail integrals are finite, splitting $\mathbb{R}$ at $0$ and applying Tonelli's theorem separately to each nonnegative term gives
\begin{align*}
\int_{\mathbb{R}} D(x)\,dx &= \big(\mathbb{E}[Z_\theta^+] - \mathbb{E}[Y^+]\big) + \big(\mathbb{E}[Y^-] - \mathbb{E}[Z_\theta^-]\big) = \mathbb{E}[Z_\theta] - \mathbb{E}[Y] = 0, \\
\int_{\mathbb{R}} x D(x)\,dx &= \frac{1}{2}\big(\mathbb{E}[(Z_\theta^+)^2] - \mathbb{E}[(Y^+)^2]\big) + \frac{1}{2}\big(\mathbb{E}[(Z_\theta^-)^2] - \mathbb{E}[(Y^-)^2]\big) \\
&= \frac{1}{2}\big(\mathbb{E}[Z_\theta^2] - \mathbb{E}[Y^2]\big) = 0,
\end{align*}
proving~(ii).

For~(iii), fix $t \in \mathbb{R}$ and $R > 0$. Writing $\mu_D := \mathbb{P}_Y - \mathbb{P}_{Z_\theta}$ (a finite signed Borel measure of total variation at most $2$) and noting $D(x) = D(-R) + \mu_D((-R, x])$ for $x \in [-R, R]$, Fubini's theorem on $[-R, R] \times (-R, R]$ gives the Lebesgue--Stieltjes integration-by-parts identity
\[
\int_{(-R, R]} e^{itx}\,dD(x) = e^{itR}D(R) - e^{-itR}D(-R) - it \int_{-R}^{R} e^{itx}D(x)\,dx.
\]
Letting $R \to \infty$, the left-hand side converges to $\int_{\mathbb{R}} e^{itx}\,dD(x) = \varphi_Y(t) - e^{-\theta t^2/2}$ by the dominated convergence theorem (as $|e^{itx}| = 1$ and $|\mu_D|(\mathbb{R}) \le 2$); the boundary terms satisfy $|e^{\pm itR}D(\pm R)| = |D(\pm R)| \to 0$ because $F_Y$ and $\Phi_\theta$ are proper CDFs; and by the dominated convergence theorem, $\int_{-R}^R e^{itx}D(x)\,dx \to \int_{\mathbb{R}} e^{itx}D(x)\,dx$ since $|e^{itx}D(x)| = |D(x)| \in L^1(\mathbb{R})$. Subtracting $1 + itx$ inside the integral is valid by~(i)--(ii), giving the displayed identity. Finally, using the elementary bound $|e^{iu} - 1 - iu| \le \min\big(\frac{1}{2}u^2,\, 2|u|\big)$ on $\{|x| \le 1\}$ (with $\frac{1}{2}(tx)^2$) and on $\{|x| > 1\}$ (with $2|tx|$) yields
\begin{align*}
|\varphi_Y(t) - e^{-\theta t^2/2}|
&\le \frac{|t|^3}{2}\int_{|x|\le 1} x^2|D(x)|\,dx + 2t^2 \int_{|x|>1} |x|\,|D(x)|\,dx \\
&\le \Big(\frac{|t|^3}{2} + 2t^2\Big)\int_{\mathbb{R}} w(x)\,|D(x)|\,dx. \qedhere
\end{align*}
\end{proof}

\begin{proof}[Proof of Theorem~\ref{thm:k_block_es}]
If $\tilde{\kappa}_m = 0$, then each $F_{X_j/\sigma_j}$ agrees with $\Phi$ almost everywhere (hence everywhere by right-continuity), so $S_m/B_m \sim \mathcal{N}(0, 1)$ and $\Delta(S_m/B_m, Z) = 0$. When $\tilde{\kappa}_m \ge 1$, both inequalities are immediate because $\Delta(S_m/B_m, Z) \le 1$, $\tilde{\kappa}_m^{k/(3k+1)} \ge 1$, and every term of $C(k, c_0)$ is nonnegative with $\frac{24}{\pi\sqrt{2\pi}} \approx 3.048 > 1$ (so $C(k, c_0) \ge 1$ and $C_1 > 1$). Assume henceforth that $\tilde{\kappa}_m \in (0, 1)$.

\emph{Step 1 (Characteristic-function difference bound per summand):} For each $1 \le j \le m$, set $Y_j := X_j / B_m$, let $Z_j \sim \mathcal{N}(0, \theta_j)$ have CDF $\Phi_{\theta_j}(x) := \Phi(x/\sqrt{\theta_j})$, and put $D_j(x) := F_{Y_j}(x) - \Phi_{\theta_j}(x)$. Changing variables $x = \sqrt{\theta_j}\,u$ in the definition of $\tilde{\kappa}_m$ yields $\tilde{\kappa}_m = \sum_{j=1}^m \tilde{\kappa}_{m,j}$, where
\[
\tilde{\kappa}_{m,j} := \int_{|x| \le 1} x^2 |D_j(x)|\,dx + \int_{|x| > 1} |x|\,|D_j(x)|\,dx = \int_{\mathbb{R}} w(x)\,|D_j(x)|\,dx.
\]
Since $\mathbb{E}[Y_j] = 0$ and $\operatorname{Var}(Y_j) = \theta_j \in (0, \infty)$, Lemma~\ref{lem:cf_ibp}(iii) directly yields, for every $t \in \mathbb{R}$,
\[
|\varphi_{Y_j}(t) - e^{-\theta_j t^2/2}| \le \Big(\frac{|t|^3}{2} + 2t^2\Big)\tilde{\kappa}_{m,j}.
\]

\emph{Step 2 (Blockwise telescoping and multilinear expansion):} Let $I_1, \dots, I_k$ be a partition of $\{1, \dots, m\}$ with $\Theta_b = \sum_{j \in I_b} \theta_j \ge c_0$ (for $k = 1$, take $I_1 = \{1, \dots, m\}$ and $c_0 = 1$). Set $U_b := \sum_{j \in I_b} Y_j$, $\tilde{\kappa}_{m,b} := \sum_{j \in I_b} \tilde{\kappa}_{m,j}$, and $\delta_b(t) := \varphi_{U_b}(t) - e^{-\Theta_b t^2/2}$. Since $|\varphi_{Y_j}(t)| \le 1$ and $e^{-\theta_j t^2/2} \le 1$, standard telescoping over $j \in I_b$ yields
\[
|\delta_b(t)| \le \sum_{j \in I_b} |\varphi_{Y_j}(t) - e^{-\theta_j t^2/2}| \le \Big(\frac{|t|^3}{2} + 2t^2\Big)\tilde{\kappa}_{m,b}, \qquad |\delta_b(t)| \le 2.
\]
By independence of the blocks $U_1, \dots, U_k$ and $\sum_{b=1}^k \Theta_b = 1$, the multilinear identity reads
\[
\varphi_{S_m/B_m}(t) - e^{-t^2/2} = \sum_{\emptyset \ne S \subsetneq \{1,\dots,k\}} \Big(\prod_{b \notin S} e^{-\Theta_b t^2/2}\Big)\Big(\prod_{b \in S} \delta_b(t)\Big) + \prod_{b=1}^k \delta_b(t).
\]

\emph{Step 3 (Esseen smoothing):} By Esseen's smoothing inequality~\cite[Ch.~II, Thm.~2a]{esseen1945} applied to $F = F_{S_m/B_m}$ and $G = \Phi$ (with $\sup_x \Phi'(x) = \varphi(0) = (2\pi)^{-1/2}$), for every $T > 0$,
\[
\Delta(S_m/B_m, Z) \le \frac{1}{\pi}\int_{-T}^{T} \frac{|\varphi_{S_m/B_m}(t) - e^{-t^2/2}|}{|t|}\,dt + \frac{24}{\pi\sqrt{2\pi}\,T}.
\]
For $k = 1$, the sum over $S \subsetneq \{1\}$ is empty, so choosing $T := \tilde{\kappa}_m^{-1/4} > 1$ gives
\begin{align*}
\Delta(S_m/B_m, Z) &\le \frac{2}{\pi}\tilde{\kappa}_m \int_0^T \Big(\frac{t^2}{2} + 2t\Big)\,dt + \frac{24}{\pi\sqrt{2\pi}\,T} \\
&= \frac{T^3\tilde{\kappa}_m}{3\pi} + \frac{2 T^2\tilde{\kappa}_m}{\pi} + \frac{24}{\pi\sqrt{2\pi}\,T} \le C_1\,\tilde{\kappa}_m^{1/4},
\end{align*}
since $T^3\tilde{\kappa}_m = \tilde{\kappa}_m^{1/4}$ and $T^2\tilde{\kappa}_m = \tilde{\kappa}_m^{1/2} < \tilde{\kappa}_m^{1/4}$. This proves~(i).

For $k \ge 2$, each proper nonempty subset $S \subsetneq \{1, \dots, k\}$ omits at least one block $b_1 \notin S$ (so $\prod_{b \notin S} e^{-\Theta_b t^2/2} \le e^{-c_0 t^2/2}$) and contains at least one block $b_0 \in S$ (bounded by $(\frac{1}{2}|t|^3 + 2t^2)\tilde{\kappa}_m$, while the remaining $|S|-1$ factors satisfy $|\delta_b(t)| \le 2$). Since $\sum_{r=1}^{k-1} \binom{k}{r} 2^{r-1} = (3^k - 2^k - 1)/2$ and $\frac{2}{\pi}\int_0^\infty (\frac{t^2}{2} + 2t)e^{-c_0 t^2/2}\,dt = (2\pi)^{-1/2}c_0^{-3/2} + 4(\pi c_0)^{-1}$, the total contribution of all $S \subsetneq \{1, \dots, k\}$ to the Esseen integral is at most
\begin{align*}
\frac{3^k - 2^k - 1}{2}\left(\frac{1}{\sqrt{2\pi}\,c_0^{3/2}} + \frac{4}{\pi c_0}\right)\tilde{\kappa}_m \\
\le \frac{3^k - 2^k - 1}{2}\left(\frac{1}{\sqrt{2\pi}\,c_0^{3/2}} + \frac{4}{\pi c_0}\right)\tilde{\kappa}_m^{\frac{k}{3k+1}}.
\end{align*}
For the remaining term $S = \{1, \dots, k\}$, AM--GM gives $\prod_{b=1}^k \tilde{\kappa}_{m,b} \le (\tilde{\kappa}_m/k)^k$, and convexity gives $(\frac{1}{2}t^3 + 2t^2)^k \le 2^{k-1}(2^{-k}t^{3k} + 2^k t^{2k}) = \frac{1}{2}t^{3k} + 2^{2k-1}t^{2k}$ for $t \ge 0$. Hence
\[
\frac{1}{\pi}\int_{-T}^{T} \frac{\prod_{b=1}^k |\delta_b(t)|}{|t|}\,dt
\le \frac{2}{\pi}\left(\frac{\tilde{\kappa}_m}{k}\right)^k \left(\frac{T^{3k}}{6k} + \frac{2^{2k-1}T^{2k}}{2k}\right).
\]
\emph{Exponent bookkeeping:} Collecting all three contributions to the Esseen bound gives terms of orders $\tilde{\kappa}_m$ (proper subsets $S \subsetneq \{1,\dots,k\}$, damped uniformly by $e^{-c_0 t^2/2}$), $\tilde{\kappa}_m^k T^{3k} + \tilde{\kappa}_m^k T^{2k}$ (the undamped full subset $S = \{1,\dots,k\}$), and $T^{-1}$ (the Esseen tail). Balancing the dominant undamped term $\tilde{\kappa}_m^k T^{3k}$ against the tail $T^{-1}$ solves $\tilde{\kappa}_m^k T^{3k} = T^{-1}$, yielding the cutoff $T := \tilde{\kappa}_m^{-\frac{k}{3k+1}} > 1$. Under this choice,
\[
T^{3k}\tilde{\kappa}_m^k = T^{-1} = \tilde{\kappa}_m^{\frac{k}{3k+1}}, \qquad
T^{2k}\tilde{\kappa}_m^k = \tilde{\kappa}_m^{\frac{k(k+1)}{3k+1}} \le \tilde{\kappa}_m^{\frac{k}{3k+1}}, \qquad
\tilde{\kappa}_m \le \tilde{\kappa}_m^{\frac{k}{3k+1}},
\]
since $\tilde{\kappa}_m \in (0, 1)$ and $\frac{k}{3k+1} < \frac{k(k+1)}{3k+1}$ as well as $\frac{k}{3k+1} < 1$. Combining all terms proves~(ii) for $k \ge 2$, while $C(1, c_0) = C_1$ recovers~(i) when $k = 1$.
\end{proof}

\begin{proof}[Proof of Proposition~\ref{prop:k_block_lower}]
\emph{Part~(i):} Fix $k \ge 1$ and $\eta \in (0, 1]$, and recall $C_\kappa = \frac{64}{3}\varphi(0) \approx 8.5108$ and $\varphi_* = \varphi(2/5)$ from the proof of Theorem~\ref{thm:sharp_lower}. Set
\[
r := r(\eta) := \min\big\{1/5,\, (\eta\sqrt{k}/C_\kappa)^{1/4}\big\} \in (0, 1/5],
\]
and let $X_1, \dots, X_k$ be independent copies of $Y_r$, constructed on a common probability space from independent pairs $(Z_b, \xi_b)$ ($1 \le b \le k$) with $Z_b \sim \mathcal{N}(0, 1)$ independent of the symmetric Rademacher variable $\xi_b \in \{-1, +1\}$ via $X_b := Z_b\mathbf{1}_{\{|Z_b|>2r\}} + \sigma_r\xi_b\mathbf{1}_{\{|Z_b|\le 2r\}}$. By Theorem~\ref{thm:sharp_lower}, $\mathbb{E}[X_b] = 0$ and $\sigma_b^2 = 1$, so $B_k^2 = k$ and $\theta_b = 1/k$. Taking singleton blocks $I_b := \{b\}$ gives $\Theta_b = 1/k = c_0$, so Assumption~(A) holds.

Since $F_{Y_r}(u) = \Phi(u)$ for $|u| \ge 2r$ and $2r \le 2/5 < 1 \le \sqrt{k} = \theta_b^{-1/2}$, the tail integral over $|u| > \sqrt{k}$ in $\tilde{\kappa}_k$ vanishes and the inner integral coincides with $\kappa_1(Y_r)$. Using the uniform bound $\kappa_1(Y_r) \le C_\kappa r^4$ from the proof of Theorem~\ref{thm:sharp_lower}, we obtain
\[
\tilde{\kappa}_k = \sum_{b=1}^k k^{-3/2}\kappa_1(Y_r) = k^{-1/2}\kappa_1(Y_r) \le k^{-1/2} C_\kappa r^4 \le \eta.
\]

Let $E := \bigcap_{b=1}^k \{|Z_b| \le 2r\}$, so $\mathbb{P}(E) = p_0^k$ with $p_0 := \mathbb{P}(|Z| \le 2r)$. On $E$, $S_k = \sigma_r \sum_{b=1}^k \xi_b$, and the vector $(\xi_1, \dots, \xi_k)$ is independent of $E$. Let $j := 0$ if $k$ is even and $j := 1$ if $k$ is odd, and set $x^* := \sigma_r j/\sqrt{k}$. Since $\sum_{b=1}^k \xi_b$ takes $k + 1$ values $\{-k, -k+2, \dots, k\}$ with mode at $j$ (having probability $\binom{k}{(k+j)/2}2^{-k}$), the maximum of these $k + 1$ probabilities is at least $(k+1)^{-1}$. Therefore the jump of $F_{S_k/\sqrt{k}}$ at $x^*$ satisfies
\[
\mathbb{P}\big(S_k/\sqrt{k} = x^*\big) \ge \mathbb{P}\Big(E \cap \Big\{\sum_{b=1}^k \xi_b = j\Big\}\Big) = p_0^k\,\binom{k}{(k+j)/2} 2^{-k} \ge \frac{p_0^k}{k+1}.
\]
Because $\Phi$ is continuous at $x^*$, this atomic discontinuity directly yields a lower bound on the Kolmogorov distance via the triangle inequality:
\begin{align*}
2\,\Delta(S_k/\sqrt{k}, Z)
&\ge |F_{S_k/\sqrt{k}}(x^*) - \Phi(x^*)| + |F_{S_k/\sqrt{k}}(x^{*-}) - \Phi(x^*)| \\
&\ge \mathbb{P}\big(S_k/\sqrt{k} = x^*\big) \ge \frac{p_0^k}{k+1}.
\end{align*}
From the proof of Theorem~\ref{thm:sharp_lower}, $r \le 1/5$ implies $p_0 \ge 4r\varphi(2r) \ge 4\varphi_* r$. Moreover, $r(\eta) \ge \eta^{1/4}/5$: if $r(\eta) = 1/5$ this holds because $\eta \le 1$, while if $r(\eta) = (\eta\sqrt{k}/C_\kappa)^{1/4}$ it holds because $k^{1/8}C_\kappa^{-1/4} \ge C_\kappa^{-1/4} \approx 0.5855 > 1/5$. Combining these estimates yields
\[
\Delta(S_k/\sqrt{k}, Z) \ge \frac{(4\varphi_* r(\eta))^k}{2(k+1)} \ge \frac{(4\varphi_*/5)^k}{2(k+1)}\,\eta^{k/4}.
\]

\emph{Part~(ii) and exponent ceiling:} For any integer $\ell \ge 1$, let $X_1, \dots, X_m$ ($m = k\ell$) be i.i.d.\ symmetric Rademacher random variables, partitioned into $k$ consecutive blocks of size $\ell$. Then $\sigma_j^2 = 1$, $B_m^2 = m$, $\theta_j = 1/m$, and $\Theta_b = \ell/m = 1/k = c_0$, so Assumption~(A) holds. By Remark~\ref{rem:lift}, $\tilde{\kappa}_m = (c_R + o(1))\,m^{-1/2}$ and $\Delta(S_m/B_m, Z) \ge \frac{1}{2}\binom{m}{\lfloor m/2 \rfloor}2^{-m} = (2\pi m)^{-1/2}(1 + o(1))$ as $\ell \to \infty$.

Finally, if $\Delta(S_m/B_m, Z) \le C(k, c_0)\,\tilde{\kappa}_m^\gamma$ held uniformly under~(A) with $c_0 = 1/k$, then part~(i) as $\eta \downarrow 0$ forces $\gamma \le k/4$, while part~(ii) as $\ell \to \infty$ forces $\gamma \le 1$. Hence $\gamma \le \min(k/4, 1)$.
\end{proof}

\begin{remark}[Collective scale and the Esseen barrier]
Using the individual-scale sum $\sum_{j=1}^m \theta_j^{3/2}\kappa_1(X_j/\sigma_j)$ in place of $\tilde{\kappa}_m$ fails for $m \ge 2$: since $\kappa_1 \le 1$ universally, the individual-scale sum is bounded by $\theta_{\max}^{1/2}$, whereas i.i.d.\ three-point arrays $\mathbb{P}(X_j = \pm\sqrt{m}) = (2m)^{-1}$, $\mathbb{P}(X_j = 0) = 1 - m^{-1}$ satisfy $\Delta(S_m/\sqrt{m}, Z) \ge \frac{1}{2}(1 - m^{-1})^m \to (2e)^{-1}$ while $\theta_{\max}^{1/2} = m^{-1/2} \to 0$. In this same example $\tilde{\kappa}_m$ remains bounded away from $0$ (numerically $\tilde{\kappa}_m \approx 0.35\text{--}0.37$ for $25 \le m \le 1000$, tending to $1/3$), confirming that $\tilde{\kappa}_m$ captures the non-Gaussian limit missed by individual-scale truncation.

The gap between the proved exponent $k/(3k+1) < 1/3$ in Theorem~\ref{thm:k_block_es}(ii) and the upper ceiling $\min(k/4, 1)$ in Proposition~\ref{prop:k_block_lower} is a limitation of the Fourier smoothing technique rather than of the problem: for $|t| > \tilde{\kappa}_m^{-1/3}$ only the trivial bound $|\delta_b(t)| \le 2$ is available in Step~3, preventing the product $\prod_{b=1}^k |\delta_b(t)|/|t|$ from remaining small past the $1/3$ barrier. Reaching the conjectured exponent $\min(k/4, 1)$ in non-Feller regimes therefore requires controlling the fully unsmoothed $k$-fold convolution $*_{b=1}^k (\nu_b - \gamma_b)$ directly in real space (for instance via convolution inequalities in the spirit of~\cite{mattner2024}) rather than via Esseen smoothing. Notice also that for $k \ge 5$, the symmetric surgery array $Y_r^{\otimes k}$ of Proposition~\ref{prop:k_block_lower}(i) only gives $\tilde{\kappa}_k^{k/4} \ll \tilde{\kappa}_k$, so the linear ceiling $\gamma \le 1$ is witnessed instead by the Rademacher arrays of part~(ii).
\end{remark}

\section*{AI-Assistance and Verification Disclosure}
AI-assisted tools were used during manuscript preparation for LaTeX editing, numerical sanity-check scripts, and independent adversarial peer-review checks. We distinguish three separate layers of verification: (i) all mathematical statements and proofs in this manuscript are established analytically by hand and verified by the author; (ii) three accompanying Python scripts (\texttt{verify\_\allowbreak rotar\_\allowbreak upper.py}, \texttt{verify\_\allowbreak rotar\_\allowbreak surgery.py}, and \texttt{verify\_\allowbreak rotar\_\allowbreak sums.py}) provide supporting numerical checks rather than proofs; and (iii) an accompanying Lean~4 file checks only four elementary algebraic identities used in the calculations (variance matching, two-region splitting, and the polynomial identity and lower bound for Case~1 of Lemma~\ref{lem:triangle_weight}); it does not formalize the analytic or measure-theoretic proofs of Theorems~\ref{thm:w1_upper}--\ref{thm:k_block_es} or Proposition~\ref{prop:k_block_lower}.

\bibliographystyle{plain}
\bibliography{references}

\begin{thebibliography}{1}

\bibitem{bobkov2026}
Sergey~G. Bobkov and Friedrich G{\"o}tze.
\newblock A quantitative cram{\'e}r--wold theorem for zolotarev distances.
\newblock {\em Electron. J. Probab.}, 31:1--19, 2026.

\bibitem{esseen1945}
Carl-Gustav Esseen.
\newblock Fourier analysis of distribution functions. a mathematical study of the laplace-gaussian law.
\newblock {\em Acta Math.}, 77:1--125, 1945.

\bibitem{mattner2024}
Lutz Mattner.
\newblock A convolution inequality, yielding a sharper berry--esseen theorem for summands zolotarev-close to normal.
\newblock {\em Theory Probab. Math. Statist.}, 111:45--122, 2024.

\bibitem{ross2011}
Nathan Ross.
\newblock Fundamentals of stein's method.
\newblock {\em Probab. Surv.}, 8:210--293, 2011.

\bibitem{rotar1978}
V.~I. Rotar'.
\newblock Non-classical estimates of the rate of convergence in the multi-dimensional central limit theorem. i.
\newblock {\em Theory Probab. Appl.}, 22(4):755--772, 1978.

\bibitem{zhilova2020}
Mayya Zhilova.
\newblock Nonclassical berry--esseen inequalities and accuracy of the bootstrap.
\newblock {\em Ann. Statist.}, 48(4):1922--1939, 2020.

\bibitem{zolotarev1997}
Vladimir~M. Zolotarev.
\newblock {\em Modern Theory of Summation of Random Variables}.
\newblock De Gruyter, 1997.

\end{thebibliography}

\end{document}